\documentclass[11pt]{amsart}
\usepackage[english]{babel}
\usepackage{amsmath, amsfonts, amssymb, amsthm, epsfig, graphicx, url, hyperref, color, tikz, cancel,subcaption,mathtools,mathrsfs}
\usepackage{enumitem,booktabs,array}
\mathtoolsset{showonlyrefs}

\newtheorem{theorem}{Theorem}[section]
\newtheorem{lemma}{Lemma}[section]
\newtheorem{corollary}{Corollary}[section]

\newtheorem{remark}{Remark}[section]

\usepackage[margin=1.3in]{geometry}

\newcounter{theor}

\newcommand{\R}{\mathbb{R}}

\newcommand{\Sn}{\mathbb{S}^{n-1}}

\newcommand{\Id}{\mathrm{Id}}

\newcommand{\dd}{\,\mathrm{d}}
\newcommand{\Tr}{\operatorname{Tr}}
\newcommand{\inte}{\operatorname{int}}

\newcommand{\Sym}{\mathcal{S}_+}

\def\esc#1{\left\langle #1\right\rangle}

\numberwithin{equation}{section}

\begin{document}

\title{Inertial Santaló-type inequalities for $\lambda$-convex bodies}

\author[F. Marín Sola]{Francisco Marín Sola}
\email{francisco.marin7@um.es}
\address{Department of Engineering and Technology of Computers, Area of Applied Mathematics, Universidad de Murcia, Spain.}

\thanks{The author is supported by the grant ``Proyecto financiado por la CARM a trav\'es de la convocatoria de Ayudas a proyectos para el desarrollo de investigaci\'on cient\'ifica y t\'ecnica por grupos competitivos, incluida en el Programa Regional de Fomento de la Investigaci\'on Cient\'ifica y T\'ecnica (Plan de Actuaci\'on 2022) de la Fundaci\'on S\'eneca-Agencia de Ciencia y Tecnolog\'ia de la Regi\'on de Murcia, REF. 21899/PI/22''. This work is also associated with grant PID2025-169523NB-I00, provisionally proposed for funding by MICIU/AEI under the 2025 “Knowledge Generation Projects” call}

\begin{abstract}
Motivated by the recent proof of Ball's conjectured Santal\'o-type inequality by
B\"or\"oczky, Patsalos, and Saroglou, we establish a sharp directional second-moment inequality for any $\lambda$-convex body $K \subset \mathbb{R}^n$ and its $\lambda$-dual $K^\lambda$ ($\lambda > 0$). This result is deduced from a sharp directional $p$-th moment inequality ($p  \geq 0$), centered at a $p$-median, for arbitrary measurable sets $A, B \subset \mathbb{R}^n$ of positive Lebesgue measure satisfying $A - B \subset B_2^n$, where $B_2^n$ is the Euclidean unit ball. From the second-moment inequality we also obtain a Loewner bound for the inertia matrices $M_K$ and $M_{K^\lambda}$, yielding sharp estimates for all power sums and elementary symmetric polynomials of the eigenvalues of $M_K M_{K^\lambda}$. In particular, our results give sharp inequalities for $\Tr(M_K)\Tr(M_{K^\lambda})$, $\Tr(M_K M_{K^\lambda})$ and $\det(M_K)\det(M_{K^\lambda})$, with equality if and only if $K$ is a Euclidean ball of radius $(2\lambda)^{-1}$. In contrast with classical polarity, neither origin-symmetry nor isotropy is needed.
\end{abstract}
\maketitle
\section{Introduction}
Let  $K \subset \R^n$ be an origin-symmetric  convex body (a compact convex set with non-empty interior satisfying $K = -K$) with polar body $K^\circ := \{y \in \R^n : \esc{ x, y}  \leq 1 \ \forall x \in K\}$. Denoting by $|\cdot|$ the $n$-dimensional Lebesgue measure or \emph{volume}, the Blaschke--Santaló inequality \cite{Bla17,San49} (see also \cite{MP90}) states that
\begin{equation}\label{eq:calssical_Santaló}
    |K||K^\circ| \leq |B_2^n|^2,
\end{equation}
with equality  if and only if $K$ is an origin-symmetric ellipsoid. Inequality  \eqref{eq:calssical_Santaló} constitutes one of the cornerstones of convex geometry and has been one of the most fruitful research topics over the last decades. Listing all contributions in this direction is beyond the scope of this manuscript; we refer the interested reader to the survey \cite{FMZ23} on the so-called \emph{volume product}, as well as to more recent developments such
as \cite{BMR24,CKLR24,CFL25,CGNT25,CW25,NT25,NT26,Rot26} and the references therein. For general background on convex geometry see also \cite{AGM,BFR26}.

In 1986, Ball \cite{Bal86,Bal88} conjectured the following strengthening of \eqref{eq:calssical_Santaló}:
\begin{equation}\label{eq:classical-ball}
\int_K \int_{K^\circ} \esc{ x, y}^2 \dd x \dd y  = \Tr(M_KM_{K^\circ}) \leq \Tr(M_{B_2^n}^2) = \frac{n\,\omega_n^2}{(n+2)^2},
\end{equation}
where $\omega_n:=|B_2^n|$, with equality again if and only if $K$ is an origin-symmetric ellipsoid. Here we write
\[
M_A := \int_A (x - \bar{x}_A) (x - \bar{x}_A)^T \dd x \qquad \mathrm{and} \qquad \bar{x}_A := |A|^{-1}\int_A x \dd x
\]
for the inertia matrix and the barycenter of a bounded measurable set $A \subset \R^n$ with $|A| > 0$. Since $K$ is assumed above to be origin-symmetric, we immediately have $\bar{x}_K = \bar{x}_{K^\circ} = 0$. Ball proved \eqref{eq:classical-ball} in the unconditional case and showed that \eqref{eq:classical-ball} implies the Blaschke--Santaló inequality \eqref{eq:calssical_Santaló} in a few lines. Recently, Böröczky, Patsalos, and Saroglou \cite{BPS} confirmed \eqref{eq:classical-ball} in full generality (along with sharp quantitative stability results). Since \eqref{eq:classical-ball} is $\mathrm{GL}(n)$-invariant, one may assume without loss of generality that $K^\circ$ (or $K$) is in isotropic position, meaning that $M_{K^\circ}$ is a scalar multiple of  the identity matrix; under this assumption, they proved the directional inequality
\begin{equation}\label{eq:bps-dir}
\int_K \esc{ x, u}^2 \dd x \int_{K^\circ} \esc{ y, u}^2 \dd y  \leq \left(\int_{B_2^n} \esc{ w, u}^2 \dd w\right)^2 \qquad \forall u \in \R^n,
\end{equation}
from which \eqref{eq:classical-ball} follows by summing over an orthonormal basis. Notice that the isotropy assumption is essential for \eqref{eq:bps-dir}, which is not $\mathrm{GL}(n)$-invariant and fails even for non-isotropic ellipsoids.

In parallel with classical polarity, there has been intense recent interest in the geometry of \emph{$\lambda$-convex bodies} (also termed \emph{ball-bodies}, \emph{$R$-ball-convex bodies}, or \emph{spindle-convex bodies}). For instance, this class has recently been the setting for several notable advances, including reverse isoperimetric inequalities \cite{DT23,DT26c,DT26a} and the resolution of Bezdek's conjecture \cite{Bez21,DT26b}, as well as extensions of classical affine and volumetric notions \cite{AAC,Bez22,SWY}. For a detailed background on this class, we refer the interested reader to \cite{AAF,BLN}. 

Fix a curvature parameter $\lambda > 0$ and set $R := \lambda^{-1}$. For any nonempty bounded set $A \subset \R^n$, its \emph{$\lambda$-dual} is defined by
\[
A^\lambda := \bigcap_{x \in A} B(x, R) \;=\; \bigl\{y \in \R^n : |x - y|  \leq \lambda^{-1} \text{ for all } x \in A\bigr\},
\]
where $B(z, r) := z + r B_2^n$ denotes the closed Euclidean ball with center $z \in \R^n$ and radius $r > 0$. A compact convex set $K \subset \R^n$ with nonempty interior is called a \emph{$\lambda$-convex body} if $K = K^{\lambda\lambda}$, i.e., if $K$ is an intersection of closed Euclidean balls of radius $R = \lambda^{-1}$. Equivalently, $K$ is a Minkowski summand of $RB_2^n$, with $K + (-K^\lambda) = R B_2^n$; when $\partial K$ is $C^2$-smooth, this holds if and only if all principal curvatures of $\partial K$ are at least $\lambda$. Note that a $\lambda$-convex body is self-dual ($K^\lambda = K$) precisely when it has constant width $R = \lambda^{-1}$. Moreover, among centrally symmetric bodies, the unique (up to translation) self-dual body is the Euclidean ball $B(0, \frac{1}{2\lambda})$ of radius $R/2=(2\lambda)^{-1}$, which satisfies $B(z, (2\lambda)^{-1})^\lambda = B(z, (2\lambda)^{-1})$ for every $z \in \R^n$. The corresponding $\lambda$-Santal\'o volume inequality (see \cite[Lemma~1.16]{AAF}) states that
\begin{equation}\label{eq:lambda-bs}
|K||K^\lambda| \leq \left|B\left(0, \frac{1}{2\lambda}\right)\right|^2 = \omega_n^2 \left(\frac{1}{2\lambda}\right)^{2n},
\end{equation}
with equality if and only if $K = B(z, (2\lambda)^{-1})$ for some $z \in \R^n$.

In light of \eqref{eq:calssical_Santaló}--\eqref{eq:lambda-bs}, it is natural to seek a Ball-type inequality in the setting of $\lambda$-convex bodies. The main purpose of this work is to establish  such an inequality, together with stronger directional, matrix, and spectral bounds for the inertia matrices of $\lambda$-convex bodies and their $\lambda$-duals. We remark that, by homogeneity, all our results for $\lambda$-convex bodies are equivalent to their counterparts for $\lambda = 1$ (see Lemma \ref{lem:reduction}), so from now on we take $\lambda = 1$ for simplicity. Adopting the terminology of \cite{AAF}, we write
\[
A^c := A^1 = \bigcap_{x \in A} B(x, 1)
\]
for the \emph{$c$-dual} of a bounded set $A \subset \R^n$. For brevity, we also set
\begin{equation}\label{eq:cn-def}
    B_1 := B\bigl(0, \tfrac{1}{2}\bigr) = \tfrac{1}{2} B_2^n \qquad \text{and} \qquad c_n := \int_{B_1} x_1^2 \dd x = \frac{\omega_n}{(n + 2)2^{n+2}}.
\end{equation}

Although our primary geometric motivation comes from $1$-convexity, where every pair $(K,K^c)$ satisfies $K - K^c =B_2^n$ (and indeed $A - A^c \subset B_2^n$ for any bounded set $A$), it is natural for us to consider \emph{admissible} pairs $(A, B)$, that is, measurable sets $A, B \subset \R^n$ of positive Lebesgue measure satisfying $A - B \subset B_2^n$.  This follows the spirit of other formulations of Santaló-type inequalities (see e.g. \cite{AKM04,Bal86,FM07,Leh09}). Moreover, admissibility forces both sets to be bounded, so their inertia matrices and all moments are finite (see Lemma \ref{lem:basic-adm}). In contrast with classical polarity, this framework is translation-invariant and reveals a notable structural feature of Ball-type inequalities under our admissibility condition: not only are origin-symmetry and isotropy completely unnecessary, but even \emph{convexity} plays no role in the inequalities or their equality characterizations. 

 This phenomenon is captured by our first main result, which is a sharp directional $p$-th moment inequality for admissible pairs. Given  $u \in \Sn$, where $\Sn$ denotes the unit sphere, and $p \geq 0$, we call $t_* \in \R$ a \emph{$p$-median} of $A$ along $u$, which  always exists and is unique when $p > 0$ (see Lemma \ref{lem:p-median}), if
\begin{equation}\label{eq:p-median}
\int_{A \cap \{\esc{x,u}> t_*\}} (\esc{x,u}- t_*)^p \dd x
\;=\;
\int_{A \cap \{\esc{x,u}< t_*\}} (t_* - \esc{ x, u})^p \dd x.
\end{equation}

\begin{theorem}\label{thm:dir-lp}
Let $(A,B)$ be an admissible pair of sets, $p  \geq 0$, and $u \in \Sn$. Let $t_*\in \R$ be a \emph{$p$-median} given by \eqref{eq:p-median}. Then
\begin{equation}\label{eq:dir-lp}
\left(\int_A |\esc{x,u}- t_*|^p \dd x\right)\left(\int_B |\esc{ y, u} - t_*|^p \dd y\right) \leq \left(\int_{B_1} |\esc{ w, u}|^p \dd w\right)^2.
\end{equation}
For any fixed  $p  \geq 0$ and $u \in \Sn$, equality holds in \eqref{eq:dir-lp} if and only if there exists $z \in \R^n$ such that $A = B = B(z, \tfrac{1}{2})$ up to sets of Lebesgue measure zero.
\end{theorem}

 Note that since $B - A = -(A - B) \subset B_2^n$, the pair $(B, A)$ is also admissible, and \eqref{eq:dir-lp} holds with $t_*$ replaced by a $p$-median of $B$ along $u$. The choice of $A$ in the statement is thus only a normalization. Moreover, at $p = 0$ \eqref{eq:dir-lp} reads $|A||B| \leq |B_1|^2$, extending \eqref{eq:lambda-bs} (with $\lambda = 1$) to admissible pairs. This can also be regarded as a direct consequence of the Brunn--Minkowski inequality for compact sets by using inner regularity of volume. It is also worth pointing out that the main idea behind Theorem \ref{thm:dir-lp} is to use the Prékopa--Leindler inequality (see Theorem \ref{thm:pld}) on the half-spaces $\{\esc{x,u} > t\}$ and $\{\esc{x,u} < t\}$, with $t \in \R$. Since the admissibility condition is translation-invariant and constrains the Minkowski addition of $A$ and $-B$, we can apply the Prékopa--Leindler inequality in each of the half-spaces, yielding two product bounds. Choosing $t = t_*$ (given by \eqref{eq:p-median}) allows us to add up the two bounds to obtain \eqref{eq:dir-lp}.

Taking $p = 2$ in Theorem \ref{thm:dir-lp} and using that the barycenter minimizes the directional second moment, we obtain the counterpart of the directional inequality \eqref{eq:bps-dir} of Böröczky, Patsalos, and Saroglou \cite{BPS}. We remark that it holds in every direction without any symmetry or isotropy assumption, and equality along a single direction characterizes the extremizers. In the following, when $K = B(z,1)$ so that $K^c$ is a singleton, we adopt the convention $\bar{x}_{K^c} := z$ and $M_{K^c} :=0$ (and analogously for any $\lambda >0$).
\begin{theorem}\label{thm:lambda-convex_norm}
Let $K \subset \R^n$ be a $1$-convex body. Then, for any $u \in \Sn$,
\begin{equation}\label{eq:main}
    \esc{M_Ku,u} \esc{M_{K^c}u,u} = \left(\int_K \esc{x - \bar{x}_K,u}^2 \dd x\right)\left(\int_{K^c} \esc{y - \bar{x}_{K^c},u}^2 \dd y\right) \leq c_n^2.
\end{equation}
For a fixed $u \in \Sn$, equality holds if and only if $K = B(z, \tfrac12)$ for some $z \in \R^n$.
\end{theorem}

By using Theorem \ref{thm:lambda-convex_norm}, we can obtain a matrix inequality in the Loewner partial order, which yields a family of spectral bounds.
\begin{theorem}\label{thm:main}
Let $K \subset \R^n$ be a $1$-convex body. Then
\begin{equation}\label{eq:loewner-main}
M_{K^c} \preceq c_n^2 M_K^{-1},
\end{equation}
where $\preceq$ denotes the Loewner partial order on symmetric positive semidefinite matrices. Equivalently, the eigenvalues $\mu_1, \dots, \mu_n$ of $M_K M_{K^c}$ all lie in $[0, c_n^2]$. In particular, for every $q > 0$ and every $k \in \{1, \dots, n\}$,
\begin{equation}\label{eq:schatten-ek}
\sum_{i=1}^n \mu_i^q \leq n c_n^{2q}
\qquad\text{and}\qquad
e_k(\mu_1, \dots, \mu_n)  \leq \binom{n}{k} c_n^{2k},
\end{equation}
where $e_k$ denotes the $k$-th elementary symmetric polynomial. Moreover, $\max_i \mu_i = c_n^2$ if and only if $K = B(z, \tfrac12)$ for some $z \in \R^n$. In particular, equality holds in \eqref{eq:loewner-main} or in \eqref{eq:schatten-ek} if and only if $K$ is such a ball.
\end{theorem}

As a consequence of Theorems \ref{thm:lambda-convex_norm} and \ref{thm:main}, we obtain the direct analogue of \eqref{eq:classical-ball}, together with  trace-product and  determinant Santaló-type inequalities.
\begin{corollary}\label{cor:lambda-convex}
Let $K \subset \R^n$ be a $1$-convex body. Then
\begin{equation}\label{eq:moi-main}
    \Tr(M_K)\,\Tr(M_{K^c}) = \left(\int_K |x - \bar{x}_K|^2 \dd x\right)\left(\int_{K^c} |y - \bar{x}_{K^c}|^2 \dd y\right) \leq (nc_n)^2. 
\end{equation}
Moreover,
\begin{equation}\label{eq:ball_lambda-convex}
    \Tr(M_KM_{K^c}) = \int_K \int_{K^c} \esc{x-\bar{x}_K, y - \bar{x}_{K^c}}^2 \dd x \dd y \leq n c_n^2,
\end{equation}
and
\begin{equation}\label{eq:det-main}
    \det(M_K)\det(M_{K^c})  \leq c_n^{2n}.
\end{equation}
Equality holds in any of these inequalities if and only if $K = B(z, \tfrac12)$ for some $z \in \R^n$.
\end{corollary}

We emphasize that \eqref{eq:moi-main} relies on the directional inequality \eqref{eq:main}, and that it is not a  consequence of \eqref{eq:loewner-main} (see Remark \ref{rem:directional-stronger}). Furthermore, as one would expect, the inequalities above contain the volume bound $|K||K^c|  \leq |B_1|^2$. Indeed, in the spirit of Ball's original argument showing that inequality \eqref{eq:classical-ball} implies \eqref{eq:calssical_Santaló}, the quantity   $\det(M_\cdot)/|\cdot|^{n+2}$ is minimized by Euclidean balls among all bounded measurable sets of positive volume (see e.g. \cite[Proposition~10.1.8]{AGM}), and hence, at fixed volume, so is $\Tr(M_\cdot )$ by the AM--GM inequality. Thus the volume bound follows directly from either \eqref{eq:moi-main} or \eqref{eq:det-main}, and also from \eqref{eq:ball_lambda-convex}.

As mentioned above, Theorems \ref{thm:lambda-convex_norm} and \ref{thm:main} and Corollary \ref{cor:lambda-convex} are equivalent to the case of $\lambda > 0$. Moreover, all three results hold for arbitrary admissible pairs $(A, B)$, with $M_K$ and $M_{K^c}$ replaced by $M_A$ and $M_B$, with equality if and only if $A = B = B(z, \tfrac12)$ up to sets of measure zero. Therefore, for the sake of generality, we will prove them for admissible pairs.

This work is organized as follows. In Section \ref{s:background} we collect notation and auxiliary results. In Section \ref{s:pth} we prove Theorem \ref{thm:dir-lp}, and derive some consequences. Finally, Section \ref{s:inertia} is devoted to the proofs of Theorems \ref{thm:lambda-convex_norm} and \ref{thm:main} and Corollary \ref{cor:lambda-convex} in the setting of admissible pairs. 

\section{Preliminaries}\label{s:background}

Throughout, we work in $\R^n$ ($n  \geq 1$) equipped with the standard Euclidean
inner product $\esc{ \cdot, \cdot }$ and norm $|\cdot|$. Recall that
$B_2^n$ denotes the closed Euclidean unit ball, $\Sn$ denotes its boundary,
$B(z, r) := z + r B_2^n$ is the closed ball with center $z \in \R^n$ and radius
$r > 0$, $|E|$ denotes the $n$-dimensional Lebesgue measure of a measurable set
$E \subset \R^n$, and $\omega_n := |B_2^n|$. We write $\Sym^n$ for the cone of
real symmetric positive semidefinite $n \times n$ matrices; for
$P, Q \in \Sym^n$, the Loewner partial order $P \preceq Q$ means that
$Q - P \in \Sym^n$, and $P \succ 0$ means that $P$ is positive
definite. As in the introduction, $e_k(P)$ ($1  \leq k  \leq n$) denotes the $k$-th
elementary symmetric polynomial in the eigenvalues of $P$ (see e.g. \cite[Ch. 1]{HJ13}).

Recall that we work with $\lambda = 1$, with $B_1 = B(0, \tfrac12)$, $c_n$ as in \eqref{eq:cn-def}, and $K^c$ the $c$-dual of $K$. When $K \subset \R^n$ is a $1$-convex body ($K = K^{cc}$), its support function $h_K(u) := \max_{x \in K} \esc{ x, u}$ ($u \in \Sn$) satisfies the duality identity
\begin{equation}\label{eq:support-duality}
h_K(u) + h_{K^c}(-u) = 1 \qquad \text{for all } u \in \Sn,
\end{equation}
or, equivalently, $K + (-K^c) = B_2^n$ (see e.g. \cite[Proposition~1.14]{AAF}). For general $\lambda > 0$, we write
\[
c_{n,\lambda} := \int_{B(0,(2\lambda)^{-1})} x_1^2 \dd x = \lambda^{-(n+2)} c_n,
\]
which is the directional second moment of the self-dual ball $B(0, (2\lambda)^{-1})$.

We first list some elementary properties of admissible pairs that will be used
throughout.
\begin{lemma}\label{lem:basic-adm}
Let $(A, B)$ be an admissible pair of sets in $\R^n$. Then:
\begin{enumerate}
\item For any $x_0 \in A$ and $y_0 \in B$, one has $A \subset B(y_0, 1)$ and
$B \subset B(x_0, 1)$; in particular, $A$ and $B$ are bounded,
$|A|, |B|  \leq \omega_n$, and all moments of $A$ and $B$ are finite.
\item Both $M_A$ and $M_B$ are strictly positive definite ($M_A \succ 0$ and
$M_B \succ 0$).
\item For every $v \in \R^n$, the simultaneously translated pair
$(A + v, B + v)$ is admissible, with $M_{A+v} = M_A$ and $M_{B+v} = M_B$.
\end{enumerate}
\end{lemma}

\begin{proof}
For i), $A - B \subset B_2^n$ means $|x - y|  \leq 1$ for all $x \in A$ and  $y \in B$, immediately giving $A \subset B(y_0, 1)$ and $B \subset B(x_0, 1)$. For ii), $M_A \succeq 0$ is clear; if $\esc{M_A u, u} = \int_A \esc{ x - \bar{x}_A, u}^2 \dd x = 0$ for some $u \in \Sn$, then $A$ is contained up to a null set in the hyperplane $\{x \in \R^n : \esc{ x - \bar{x}_A, u} = 0\}$, contradicting $|A| > 0$. Property iii) is immediate from $(A + v) - (B + v) = A - B$ together with $\bar x_{K+ v} = \bar{x}_K + v$ for any bounded measurable set $K \subset \R^n$ with $|K| > 0$.
\end{proof}

The next lemma records the exact reduction from $\lambda$-convex bodies to
admissible pairs (including the degenerate singleton case and the upgrade from
almost-everywhere equality to set equality).

\begin{lemma}\label{lem:reduction}
Let $\lambda > 0$ and let $K \subset \R^n$ be a $\lambda$-convex body.
\begin{enumerate}
\item Setting $\widetilde{K} := \lambda K$, the body $\widetilde{K}$ is $1$-convex with $\widetilde{K}^c = \lambda K^\lambda$, $M_{\widetilde{K}} = \lambda^{n+2} M_K$ and $M_{\widetilde{K}^c} = \lambda^{n+2} M_{K^\lambda}$.
\item If $\lambda = 1$ and $K$ is not a closed Euclidean ball of radius $1$, then $|K^c| > 0$, so $(K, K^c)$ is an admissible pair.
\item If a convex body $K \subset \R^n$ satisfies $K = B(z, \tfrac{1}{2})$ up to a set of Lebesgue measure zero for some $z \in \R^n$, then $K = B(z, \tfrac{1}{2})$.
\end{enumerate}
\end{lemma}

\begin{proof}
For i), $ y \in \lambda K^\lambda$ if and only if $|\lambda^{-1} y - x|  \leq \lambda^{-1}$ for all $x \in K$, which is equivalent to $|y - \tilde{x}|  \leq 1$ for all $\tilde{x} \in \lambda K$, i.e., $y \in \widetilde{K}^c$. Applying this twice gives $\widetilde{K}^{cc} = \lambda K^{\lambda\lambda} = \widetilde{K}$. The change of variables $\tilde{x} = \lambda x$ yields $\bar{x}_{\widetilde{K}} = \lambda \bar{x}_K$ and $M_{\widetilde{K}} = \lambda^{n+2} M_K$, and likewise $M_{\widetilde{K}^c} = \lambda^{n+2} M_{K^\lambda}$ (trivially when $K^\lambda$ is a singleton).

For ii), since $K = K^{cc} = \bigcap_{y \in K^c} B(y, 1)$ is bounded, $K^c$ is nonempty. If $K^c = \{z\}$ were a singleton, then $K = \{z\}^c = B(z, 1)$, contrary to hypothesis. Hence $K^c$ contains two distinct points $p \neq q$. Because $K \subset B(p, 1) \cap B(q, 1)$ has nonempty interior, we have $|p - q| < 2$. Set $m := \frac{p + q}{2}$ and $a := \frac{|p - q|}{2} \in (0, 1)$. For every $x \in K$, the parallelogram law gives
\[
|x - m|^2 = \frac{1}{2}\bigl(|x - p|^2 + |x - q|^2\bigr) - a^2  \leq 1 - a^2.
\]
Letting $\rho := 1 - \sqrt{1 - a^2} > 0$, every $y \in B(m, \rho)$ satisfies $|x - y|  \leq |x - m| + |m - y|  \leq \sqrt{1 - a^2} + \rho = 1$ for all $x \in K$. Thus $B(m, \rho) \subset K^c$, so $|K^c|  \geq \rho^n \omega_n > 0$. Since $|K| > 0$ and $K - K^c \subset B_2^n$, the pair $(K, K^c)$ is admissible.

For iii), we have, for any $x \in \inte(K)$ and any $\varepsilon > 0$, that the nonempty open set $\inte(B(x, \varepsilon)) \cap \inte(K)$ has positive measure and therefore intersects $B(z,\tfrac{1}{2})$. Since $B(z,\tfrac{1}{2})$ is closed, we have $x \in B(z,\tfrac{1}{2})$ and hence $\inte(K) \subset B(z,\tfrac{1}{2})$. Taking closures yields $K = \overline{\inte(K)} \subset B(z,\tfrac{1}{2})$. Reversing the roles of $K$ and $ B(z,\tfrac{1}{2})$ gives $ B(z,\tfrac{1}{2})\subset K$, so $K =  B(z,\tfrac{1}{2})$.
\end{proof}

\begin{remark}\label{rem:reduction}
    By Lemma \ref{lem:reduction} i) and the identity $c_{n,\lambda} = \lambda^{-(n+2)} c_n$, all powers of $\lambda$ cancel when Theorems \ref{thm:lambda-convex_norm} and \ref{thm:main} and Corollary \ref{cor:lambda-convex} are applied to $\lambda K$. Hence, for every $\lambda > 0$ and every $\lambda$-convex body $K \subset \R^n$, these results are equivalent to the inequalities
\[
\esc{M_Ku,u}\esc{M_{K^\lambda}u,u}  \leq c_{n,\lambda}^2 \quad (u \in \Sn),
\qquad
M_{K^\lambda} \preceq c_{n,\lambda}^2M_K^{-1},
\]
\[
\Tr(M_K M_{K^\lambda})  \leq n c_{n,\lambda}^2,
\qquad
\Tr(M_K)\Tr(M_{K^\lambda})  \leq (n\, c_{n,\lambda})^2,
\]
together with \eqref{eq:schatten-ek} and \eqref{eq:det-main} with $K^c$ and $c_n$ replaced by $K^\lambda$ and $c_{n,\lambda}$. In each case, equality holds if and only if $K = B(z, (2\lambda)^{-1})$ for some $z \in \R^n$.
\end{remark}

We now record an elementary linear-algebraic lemma that will be used to deduce the Loewner bound \eqref{eq:loewner-main} from  the directional inequality \eqref{eq:main}. Since we could not locate a reference in the literature, we include its short
proof for completeness.

\begin{lemma}\label{lem:loewner}
Let $X, Y \in \Sym^n$  satisfy
\begin{equation}\label{eq:loewner-hyp}
\esc{X u, u}\esc{Y u, u} \leq |u|^4 \quad \text{for all } u \in \R^n.
\end{equation}
Then
$$
X^{1/2} Y X^{1/2} \preceq \Id.
$$
In particular, if $X \succ 0$, then $Y \preceq X^{-1}$.  Moreover, let $\mu_1,\dots,\mu_n$ denote the eigenvalues of $X^{1/2} Y X^{1/2}$. If $\max_i \mu_i = 1$ and $w \in \Sn$ is a corresponding unit eigenvector, then $ X^{1/2} w$ attains equality in \eqref{eq:loewner-hyp}.
\end{lemma}

\begin{proof}
Let $\mu := \max_i \mu_i  \geq 0$. If $\mu = 0$ there is nothing to prove. Otherwise, take a unit eigenvector $w \in \Sn$, and set $u := X^{1/2} w$. Then $\esc{ Y u, u} = \esc{ X^{1/2} Y X^{1/2} w, w} = \mu > 0$, so $u \neq 0$, and $|u|^2 =  \esc{X w, w}$. By the Cauchy--Schwarz inequality,
\[
\esc{X u, u} = |X w|^2 = |X w|^2|w|^2 \geq \esc{ X w, w}^2 = |u|^4.
\]
Combining this with \eqref{eq:loewner-hyp} gives
$$
\mu = \esc{Y u, u} \leq \frac{\esc{X u, u}}{|u|^4}\esc{Y u, u} \leq 1,
$$
and therefore $X^{1/2} Y X^{1/2} \preceq \Id$. When $X \succ 0$, conjugating by
$X^{-1/2}$ immediately yields $Y \preceq X^{-1}$. Finally, if $\mu = 1$, then
every inequality in the preceding display must be an equality, so $u = X^{1/2} w$
attains equality in \eqref{eq:loewner-hyp}.
\end{proof}

We also recall the following classical result sometimes called the Schur--Horn theorem (see \cite[Th.~4.3.48]{HJ13}). 
\begin{theorem}[\cite{HJ13}]\label{thm:Schur-Horn}
    Let $d = (d_1,\dots, d_n), \lambda = (\lambda_1,\dots,\lambda_n) \in \R^n$, with $d_1\geq \dots\geq d_n$ and $\lambda_1\geq \dots\geq \lambda_n$. Then, there exists a real symmetric matrix with eigenvalues $\lambda_1, \dots, \lambda_n$ and main diagonal $d$ if and only if
    $$
    \sum_{i = 1}^k d_i \leq \sum_{i=1}^k\lambda_i \quad (k = 1,\dots, n-1), \quad \mathrm{and} \quad \sum_{i=1}^n d_i = \sum_{i=1}^n \lambda_i.
    $$
\end{theorem}

The next lemma is a consequence of Theorem \ref{thm:Schur-Horn} and will be crucial to complete the proof of Corollary \ref{cor:lambda-convex}.

\begin{lemma}\label{lem:schur-horn}
For every real symmetric $n \times n$ matrix $M$, there exists an orthonormal basis $w_1, \dots, w_n$ of $\R^n$ such that
\[
\esc{ M w_i, w_i} \;=\; \frac{1}{n}\Tr(M) \qquad \text{for all } i = 1, \dots, n.
\]
\end{lemma}

\begin{proof}
Let $\lambda = (\lambda_1,\dots,\lambda_n) \in \R^n$ be the eigenvalues of $M$ ordered so that $\lambda_1\geq \dots\geq \lambda_n$. Setting 
$$
\mu := \frac{1}{n} \Tr(M) = \frac{1}{n}\sum_{i=1}^n \lambda_i \quad \mathrm{and} \quad d:= (\mu,\dots,\mu) \in \R^n,
$$
we have that 
$$
\sum_{i=1}^n d_i = n \mu = \sum_{i=1}^n \lambda_i.
$$
Moreover, for any $k \in \{1,\dots,n-1\}$, the average of the $k$ largest eigenvalues is at least the overall average, i.e.,
$$
\frac{1}{k}\sum_{i=1}^k \lambda_i \geq \frac{1}{n}\sum_{i=1}^n\lambda_i = \mu.
$$
Hence, 
$$
\sum_{i=1}^kd_i = k\mu \leq \sum_{i=1}^k \lambda_i,
$$
and applying Theorem \ref{thm:Schur-Horn} to $d$ and $\lambda$, we get a real symmetric matrix $A$ with eigenvalues $\lambda_1\geq \dots\geq \lambda_n$ and main diagonal $d$. Since both $A$ and $M$ have the same eigenvalues, they are orthogonally similar. Thus, there exists an orthonormal basis $w_1, \dots, w_n$ of $\R^n$ such that 
$$
\esc{Mw_i,w_i} = A_{ii} = \mu = \frac{1}{n}\Tr(M)
$$
for each $i = 1,\dots, n$.
\end{proof}

We finish this section by recalling  the classical Pr\'ekopa--Leindler inequality \cite{Lei,Pre} together with Dubuc's equality characterization \cite{Dub}. Note that we state only the $t = \frac{1}{2}$ case of the theorem.

\begin{theorem}[Pr\'ekopa--Leindler--Dubuc]\label{thm:pld}
Let $f, g, h : \R^n \to [0, \infty)$ be integrable functions such that
\[
h\left(\frac{x + y}{2}\right)  \geq \sqrt{f(x)\, g(y)} \qquad \text{for all } x, y \in \R^n.
\]
Then
\begin{equation}\label{eq:pl}
\left(\int_{\R^n} f(x) \dd x\right)\left(\int_{\R^n} g(y) \dd y\right)  \leq\left(\int_{\R^n} h(w) \dd w\right)^2.
\end{equation}
If, in addition, $f, g, h$ have positive integrals, $h$ is log-concave and equality holds in \eqref{eq:pl}, then there exist $a > 0$ and $v \in \R^n$ such that
\[
f(x) = a\, h(x - v) \quad \text{and} \quad g(y) = a^{-1}\, h(y + v) \qquad \text{for a.e. } x, y \in \R^n.
\]
\end{theorem}

\section{The directional  \texorpdfstring{$p$}--th moment inequality}\label{s:pth}

We begin by proving the existence of the $p$-median defined by \eqref{eq:p-median}.
\begin{lemma}\label{lem:p-median}
Let $A \subset \R^n$ be a bounded measurable set with $|A| > 0$, $u \in \Sn$ and $p  \geq 0$. Then, the function $\Phi_A : \R \to \R$,  given by
$$
\Phi_A(t) := \int_{A \cap \{\esc{x,u}> t\}} (\esc{x,u}- t)^p \dd x - \int_{A \cap \{\esc{x,u}< t\}} (t - \esc{ x, u})^p \dd x,
$$
has a zero, that is, $A$ has a $p$-median along $u$. Moreover, this zero is unique when $p > 0$.
\end{lemma}

\begin{proof}
Set $a_- := \mathrm{ess\,inf}_{x \in A}\esc{x, u}$ and $a_+ := \mathrm{ess\,sup}_{x \in A}\esc{x, u}$. Since $A$ is bounded and $|A| > 0$, we have $-\infty < a_- < a_+ < + \infty$. By dominated convergence (for $p = 0$, using also that hyperplanes are null sets), $\Phi_A$ is continuous and nonincreasing on $\R$ (strictly decreasing on $(a_-, a_+)$ when $p > 0$), with $\Phi_A(a_-) > 0 > \Phi_A(a_+)$. Hence there exists $t_* \in (a_-,a_+)$ such that $\Phi_A(t_*) = 0$. Since $\Phi_A$ is nonincreasing, it is positive on $(-\infty, a_-]$ and negative on $[a_+, \infty)$, so every zero of $\Phi_A$ lies in $(a_-, a_+)$. Therefore, $t_*$ is unique when $p > 0$.
\end{proof}

\begin{proof}[Proof of Theorem \ref{thm:dir-lp}]
    First note that, by Lemma \ref{lem:basic-adm} i), $A$ and $B$ are bounded, so all the integrals below are finite. For any $t \in \R$, set $A^{(t)} = A-tu$ and $B^{(t)} = B-tu$. By Lemma \ref{lem:basic-adm} iii), the pair $(A^{(t)},B^{(t)})$ is admissible for every $t \in \R$. Let $H_u^\pm := \{x \in \R^n : \pm\esc{x, u} > 0\}$. For any bounded measurable $E \subset \R^n$, we write 
$$
I_\pm(E) := \int_{E \cap H_u^\pm} |\esc{ x, u}|^p \dd x,
\quad
I(E) := I_+(E) + I_-(E) \;=\; \int_E |\esc{ x, u}|^p \dd x.
$$

Fixing $t \in \R$, we define $F,G,H : \R^n \to [0,+\infty)$, supported on $H_u^+$, by:
$$
F(x) := \esc{x,u}_+^p\mathbf{1}_{A^{(t)} \cap H_u^+}(x),
\quad
G(y) := \esc{y,u}_+^p\mathbf{1}_{(-B^{(t)}) \cap H_u^+}(y),
\quad
H(w) := \esc{w,u}_+^p\mathbf{1}_{B_1\cap H_u^+}(w).
$$
Notice that $\int_{\R^n} F = I_+(A^{(t)})$, $\int_{\R^n} G = I_-(B^{(t)})$, and by symmetry of $B_1$,
$$
I_0:= \int H = \frac{1}{2}\int_{B_1}|\esc{w,u}|^p\dd w > 0.
$$

We now verify that $F,G$ and $H$ satisfy the hypotheses of Theorem  \ref{thm:pld}. If $F(x) = 0$ or $G(y) = 0$, there is nothing to show. Otherwise, let $x \in A^{(t)} \cap H_u^+$ and $y \in (-B^{(t)})\cap H_u^+$. Setting $w = \frac{x+y}{2}$,  we have that $\esc{w,u} = \frac{1}{2}(\esc{x,u} + \esc{y,u}) > 0$, so $w \in H^+_u$. Furthermore, since $-y \in B^{(t)}$, the admissibility condition of $(A^{(t)},B^{(t)})$ implies that $|w| = \frac{1}{2}|x - (-y)| \leq \frac{1}{2}$, so $w \in B_1$. Finally, by the AM--GM inequality,
$$
\sqrt{\esc{x,u}^p\esc{y,u}^p} \leq \left(\frac{\esc{x,u} + \esc{y,u}}{2}\right)^p = \esc{w,u}^p.
$$
Therefore, $H\left(\frac{x + y}{2}\right) \geq \sqrt{F(x)G(y)}$ holds for all $x,y \in \R^n$. Applying Theorem \ref{thm:pld} yields
\begin{equation}\label{Prekopa-consequence-1}
    I_+(A^{(t)})I_-(B^{(t)}) \leq I_0^2,
\end{equation}
and repeating the same argument with $u$ replaced by $-u$ in the definition of $F$, $G$ and $H$ we get
\begin{equation}\label{Prekopa-consequence-2}
    I_-(A^{(t)}) I_+(B^{(t)}) \leq I_0^2,
\end{equation}
for every $t \in \R$.

Let now $t_*$ be a $p$-median given by Lemma \ref{lem:p-median}. Taking the admissible pair $(A^{(t_*)},B^{(t_*)})$, observing that $I_+(A^{(t_*)}) = I_-(A^{(t_*)}) = \frac{1}{2}I(A^{(t_*)})$, and adding \eqref{Prekopa-consequence-1} and \eqref{Prekopa-consequence-2} at $t = t_*$, we obtain
$$
\frac{1}{2}I(A^{(t_*)})I(B^{(t_*)}) \leq 2I_0^2,
$$
which proves \eqref{eq:dir-lp}.

For the equality characterization, sufficiency is immediate:  if
$A = B = B(z, \tfrac{1}{2})$ up to sets of Lebesgue measure zero, then
$\Phi_A = \Phi_{B(z, 1/2)}$ is strictly decreasing on
$[\esc{z, u} - \tfrac{1}{2}, \esc{z, u} + \tfrac{1}{2}]$ for
all $p  \geq 0$, so $t_* = \esc{z, u}$ is the unique $p$-median of $A$
along $u$, and translation by $-z$ yields equality in \eqref{eq:dir-lp}.

Conversely, suppose equality holds in \eqref{eq:dir-lp} for a fixed $p \geq 0$ and $u \in \Sn$. Then equality must hold in both \eqref{Prekopa-consequence-1} and \eqref{Prekopa-consequence-2} at $t = t_*$. Since $I_0 >0$ all four integrals  $I_+(A^{(t_*)}), I_-(A^{(t_*)}), I_+(B^{(t_*)}), I_-(B^{(t_*)})$ are strictly positive. Moreover, $H$ is log-concave on $\R^n$ for all $p  \geq 0$, because $B_1 \cap H_u^+$ is convex and on it
$\log H(w) = p\log\esc{w, u}$ is concave. Applying  Dubuc's equality characterization (Theorem \ref{thm:pld}) to \eqref{Prekopa-consequence-1} at $t = t_*$, there exist $a_1 > 0$ and $v_1 \in \R^n$ such that
\begin{equation}\label{eq:dubuc-1}
F(x) = a_1\, H(x - v_1) \quad\text{and}\quad G(y) = a_1^{-1}\, H(y + v_1) 
\end{equation}
for a.e. $x, y \in \R^n$.  Since $a_1 > 0$ and $\esc{ w, u}^p > 0$ on
$H_u^+$ for all $p  \geq 0$, comparing positivity sets in \eqref{eq:dubuc-1}
yields, up to sets of measure zero,
$$
A^{(t_*)} \cap H_u^+ = (B_1 \cap H_u^+) + v_1
\qquad \text{and} \qquad
(-B^{(t_*)}) \cap H_u^+ = (B_1 \cap H_u^+) - v_1.
$$
Thus, 
$$
(B_1\cap H_u^+) + v_1 \subset \overline{H_u^+} \quad\text{and}\quad (B_1\cap H_u^+) - v_1 \subset \overline{H_u^+},
$$
and since $\inf_{w\in\mathrm{int}(B_1 \cap H_u^+)}\esc{w,u} = 0$, we have that $\esc{v_1,u} \geq 0$ and $\esc{-v_1,u}\geq 0$,  implying that $v_1 \in u^\perp$. Consequently, $\esc{x-v_1,u} = \esc{x,u}$, whence $a_1 = 1$.

Similarly, applying the same argument to the equality case of \eqref{Prekopa-consequence-2} (with $u$ replaced by $-u$) gives $v_2\in u^\perp$ such that, up to sets of measure zero, 
$$
A^{(t_*)} \cap H_u^- = (B_1\cap H^-_u )+ v_2 \quad \text{and} \quad (-B^{(t_*)})\cap H^-_u = (B_1\cap H^-_u) - v_2.
$$

We claim that $v_1 = v_2$. When $n = 1$, we have $u^\perp = \{0\}$ and hence
$v_1 = v_2 = 0$. Assume now that $n  \geq 2$ and $v_1 \neq v_2$. Let
$e := (v_1 - v_2)/|v_1 - v_2| \in \Sn \cap u^\perp$,
$0 < \delta < \min\{\tfrac12, \tfrac12|v_1 - v_2|\}$, and consider
$$
x_0 = v_1 + \delta u + \left(\tfrac{1}{2} - \delta\right)e
\quad \mathrm{and} \quad
y_0 = v_2 + \delta u - \left(\tfrac{1}{2} - \delta\right)e.
$$
Taking into account that $e \in u^\perp$, we have
$|\pm\delta u + (\tfrac12-\delta)e|^2 = \delta^2 + (\tfrac12-\delta)^2
= \tfrac14 - \delta(1-2\delta) < \tfrac14$,
while $\esc{x_0 - v_1, u} = \delta > 0$ and $\esc{-y_0 + v_2, u} = -\delta < 0$.
Hence $x_0 - v_1 \in \inte(B_1 \cap H_u^+)$ and
$-y_0 + v_2 \in \inte(B_1 \cap H_u^-)$, so there exists $r > 0$ with
$$
B(x_0, r) \subset (B_1 \cap H_u^+) + v_1
\quad \mathrm{and} \quad
B(-y_0, r) \subset (B_1 \cap H_u^-) - v_2 .
$$
Since $A^{(t_*)} \cap H_u^+ = (B_1 \cap H_u^+) + v_1$ and
$(-B^{(t_*)}) \cap H_u^- = (B_1 \cap H_u^-) - v_2$ up to null sets, both balls
meet the corresponding sets in positive measure. Thus there are
$x \in A^{(t_*)} \cap B(x_0, r)$ and $y \in B^{(t_*)} \cap B(y_0, r)$.
As $x_0 - y_0 = v_1 - v_2 + (1 - 2\delta)e = (|v_1 - v_2| + 1 - 2\delta)\,e$,
the admissibility of $(A^{(t_*)}, B^{(t_*)})$ gives
$$
1 \ \geq\ |x - y| \ \geq\ |x_0 - y_0| - 2r \ =\ 1 + |v_1 - v_2| - 2\delta - 2r ,
$$
which yields a contradiction by taking $r < \tfrac12|v_1 - v_2| - \delta $ if needed. Thus $v_1 = v_2$.

Setting $v := v_1 = v_2 \in u^\perp$ and combining the open half-spaces $H_u^+$
and $H_u^-$ (since $|u^\perp| = 0$), we conclude that
$A^{(t_*)} = B_1 + v$ and $B^{(t_*)} = B_1 + v$ up to sets of Lebesgue measure
zero. Translating back by $+t_* u$ and setting $z := v + t_* u \in \R^n$ gives
$A = B = B(z, \tfrac{1}{2})$ up to sets of Lebesgue measure zero, completing the
equality characterization.
\end{proof}

We now record several consequences of Theorem \ref{thm:dir-lp}. Parts iii)--iv) will be used to prove Theorem \ref{thm:lambda-convex_norm}.
\begin{corollary}\label{cor:dir-lp}
Let $(A,B)$ be an admissible pair of sets. Then:
\begin{enumerate}
\item Whenever at least one of $A, B$ is origin-symmetric one has
\begin{equation}\label{eq:dir-lp-unshifted}
\left(\int_A |\esc{ x, u}|^p \dd x\right)\left(\int_B |\esc{ y, u}|^p \dd y\right) \leq \left(\int_{B_1} |\esc{ w, u}|^p \dd w\right)^2
\end{equation}
for all $u \in \Sn$ and $p \geq 0$.
\item For $p = 1$ and any $u \in \Sn$, the unique $1$-median is $\esc{\bar{x}_A, u}$. In particular, \eqref{eq:dir-lp-unshifted}  holds (with $p = 1$) if $A$ or $B$ has barycenter at the origin.

\item For any $u \in\Sn$, letting $t_*$ be the $2$-median of $A$
along $u$,
\begin{equation}\label{eq:dir-p2-bonus}
\Bigl(\esc{ M_A u, u} + (\esc{\bar{x}_A, u} - t_*)^2 |A|\Bigr)
\Bigl(\esc{M_B u, u}+ (t_* - \esc{\bar{x}_B, u})^2 |B|\Bigr)
\leq c_n^2.
\end{equation}
Thus, for any $u \in \R^n$,
\begin{equation}\label{eq:dir-p2}
\esc{M_A u, u}\esc{M_B u, u}\leq c_n^2|u|^4.
\end{equation}

\item For a fixed $u \in \Sn$, equality holds in \eqref{eq:dir-p2-bonus} or
in \eqref{eq:dir-p2} if and only if there exists $z \in \R^n$
such that $A = B = B(z, \tfrac{1}{2})$ up to sets of Lebesgue measure zero.
Under the hypotheses of i) or the unshifted case ($\bar{x}_A = 0$ or $\bar{x}_B = 0$) of ii), equality holds in \eqref{eq:dir-lp-unshifted} for a fixed $u \in \Sn$ if and only if $A = B = B_1$ up to sets of measure zero.
\end{enumerate}
\end{corollary}
\begin{proof}

For i), if $A = -A$, the change of variables $x \mapsto -x$ gives
$\Phi_A(0) = 0$, so $t_* = 0$ is a $p$-median of $A$ along $u$ and
Theorem \ref{thm:dir-lp} gives \eqref{eq:dir-lp-unshifted}. If instead $B = -B$,
then $B - A = -(A - B) \subset B_2^n$, so $(B, A)$ is also an admissible pair
with $t_* = 0$ as a $p$-median (of $B$ along $u$), and applying Theorem \ref{thm:dir-lp} to
$(B, A)$ again yields \eqref{eq:dir-lp-unshifted}.

For ii), we have at $p = 1$  that
$$
\Phi_A(t) = \int_A (\esc{x,u}- t) \dd x
= |A|\bigl(\esc{\bar{x}_A, u} - t\bigr),
$$
whose unique root is $t_*= \esc{\bar{x}_A, u}$. In particular, if $\bar{x}_A=0$, then $t_* = 0$ yields \eqref{eq:dir-lp-unshifted}. The case of $\bar{x}_B=0$ is identical by considering $(B,A)$. 

To prove iii) observe that since
$\int_A \esc{x - \bar{x}_A, u}\dd x = 0$, expanding the square gives
\begin{align*}
\int_A |\esc{x,u}- t_*|^2 \dd x
&= \int_A \bigl(\esc{ x - \bar{x}_A, u} + (\esc{\bar{x}_A, u} - t_*)\bigr)^2 \dd x \\
&= \int_A \esc{ x - \bar{x}_A, u}^2 \dd x + (\esc{\bar{x}_A, u} - t_*)^2 |A| \\
&= \esc{M_A u, u} + (\esc{\bar{x}_A, u} - t_*)^2 |A|,
\end{align*}
and the same identity holds for $B$. Multiplying the two identities and
applying \eqref{eq:dir-lp} with $p = 2$ yields \eqref{eq:dir-p2-bonus}.
Moreover, \eqref{eq:dir-p2} follows from \eqref{eq:dir-p2-bonus} by homogeneity and the bound
$$
\esc{M_A u, u}\esc{M_B u, u}
\leq \Bigl(\esc{M_A u, u} + (\esc{\bar{x}_A, u} - t_*)^2 |A|\Bigr)
    \Bigl(\esc{M_B u, u}+ (t_* - \esc{\bar{x}_B, u})^2 |B|\Bigr).
$$

Finally, for iv), equality for a fixed $u \in \Sn$ in any of these
inequalities forces equality in the corresponding instance of
Theorem \ref{thm:dir-lp}, giving $A = B = B(z, \tfrac{1}{2})$ up to sets of
Lebesgue measure zero for some $z \in \R^n$. Under i) (at least one of
$A, B$ is origin-symmetric) or the $\bar{x}_A = 0$ or $\bar{x}_B = 0$ case of ii), this
further forces $z = 0$, so $A = B = B_1$ up to null sets. Sufficiency is
immediate in every case.
\end{proof}

\section{Consequences for inertia matrices}\label{s:inertia}

This section is devoted to proving Theorems \ref{thm:lambda-convex_norm} and \ref{thm:main} and
Corollary \ref{cor:lambda-convex}. We recall that, by Lemma \ref{lem:reduction} i) and Remark \ref{rem:reduction}, it suffices to consider $\lambda = 1$. Moreover, if $K = B(z, 1)$ is a closed unit ball, then $K^c = \{z\}$ is a singleton and $M_{K^c} = 0$ by convention, so all
inequalities in Theorems \ref{thm:lambda-convex_norm} and \ref{thm:main} and
Corollary \ref{cor:lambda-convex} trivially  hold. Otherwise, by
Lemma \ref{lem:reduction} ii), the pair $(K, K^c)$ is admissible, and
by Lemma \ref{lem:reduction} iii) almost-everywhere equality with
$B(z, \tfrac{1}{2})$ implies exact set equality $K = B(z, \tfrac{1}{2})$.
Accordingly, we prove the results below for arbitrary admissible pairs $(A, B)$.

\begin{proof}[Proof of Theorem \ref{thm:lambda-convex_norm}]
For any admissible pair $(A, B)$, the inequality \eqref{eq:main} and its equality characterization up to sets of Lebesgue measure
zero are given directly by Corollary \ref{cor:dir-lp} iii)--iv)
(specifically \eqref{eq:dir-p2}).
\end{proof}

\begin{proof}[Proof of Theorem \ref{thm:main}]
Let $(A,B)$ be an admissible pair. By Lemma \ref{lem:basic-adm} ii), $M_A \succ 0$ and $M_B \succ 0$. Set $X := c_n^{-1} M_A$ and $Y := c_n^{-1} M_B$. By Corollary \ref{cor:dir-lp} iii), specifically \eqref{eq:dir-p2}, we have $\esc{ X u, u}\esc{ Y u, u}  \leq |u|^4$ for every $u \in \R^n$. Hence Lemma \ref{lem:loewner} gives $Y \preceq X^{-1}$, that is,
$$
M_B \preceq c_n^2 M_A^{-1}.
$$
Thus, all the eigenvalues $\mu_1, \dots, \mu_n$ of $M_AM_B$ lie in $(0, c_n^2]$.
Consequently, for every $q > 0$ and every $k \in \{1, \dots, n\}$,
$$
\sum_{i=1}^n \mu_i^q  \leq n c_n^{2q}
\qquad\text{and}\qquad
e_k(\mu_1, \dots, \mu_n)  \leq \binom{n}{k} c_n^{2k}.
$$

For the equality characterization, if $A = B = B(z, \tfrac{1}{2})$ up to null sets, then $M_A = M_B = c_n\,\Id$, so $M_B = c_n^2 M_A^{-1}$ and $\mu_1 = \dots = \mu_n = c_n^2$; hence equality holds in all the inequalities above. Conversely, assume that $\max_i \mu_i = c_n^2$.  Since
$$
M_A M_B = M_A^{1/2}\bigl(M_A^{1/2} M_B M_A^{1/2}\bigr)M_A^{-1/2},
$$
the matrices $M_A M_B$ and $M_A^{1/2} M_B M_A^{1/2}$ have the same eigenvalues. Hence, the largest eigenvalue of $X^{1/2}YX^{1/2}$ is one. Note that this is the case whenever equality holds in the Loewner bound \eqref{eq:loewner-main}, or in any of the inequalities in \eqref{eq:schatten-ek} for some $q > 0$ or some $1  \leq k  \leq n$. Moreover, Lemma \ref{lem:loewner} implies the existence of a nonzero vector $u \in \R^n$ achieving equality in \eqref{eq:dir-p2}. Applying Corollary \ref{cor:dir-lp} iv) to $u/|u| \in \Sn$, we conclude that $A = B = B(z, \tfrac{1}{2})$ up to sets of measure zero for some $z \in \R^n$.
\end{proof}

\begin{proof}[Proof of Corollary \ref{cor:lambda-convex}]
Let $(A,B)$ be an admissible pair, and let $\mu_1, \dots, \mu_n$ be the eigenvalues of $M_A M_B$. For \eqref{eq:ball_lambda-convex} and \eqref{eq:det-main}, simply note that
$$
\int_A\int_B \esc{x - \bar x_A,y - \bar x_B}^2 \dd x \dd y = \Tr(M_AM_B) = \sum_{i=1}^n \mu_i
$$
and
$$
\det(M_A)\det(M_B) = \det(M_A M_B) = e_n(\mu_1, \dots, \mu_n).
$$
Hence both bounds, together with their equality characterizations, follow from Theorem \ref{thm:main} (for admissible pairs) by taking $q = 1$ and $k = n$ in \eqref{eq:schatten-ek}, respectively.

For \eqref{eq:moi-main}, by Lemma \ref{lem:schur-horn} we can choose an orthonormal basis $w_1, \dots, w_n$ of $\R^n$ such that $\esc{ M_A w_i, w_i} = \frac{1}{n}\Tr(M_A)$ for every $i = 1, \dots, n$. Applying \eqref{eq:dir-p2} to $u = w_1, \dots, w_n$ and summing gives
$$
\frac{1}{n}\Tr(M_A)\Tr(M_B) = \sum_{i=1}^n \esc{M_A w_i, w_i}\esc{M_B w_i, w_i} \leq n c_n^2,
$$
which yields the desired bound. For the equality characterization, if $A = B = B\bigl(z,\frac{1}{2}\bigr)$ up to null sets, then $M_A = M_B = c_n\Id$ and equality holds. Conversely, if $\Tr(M_A)\Tr(M_B) = (nc_n)^2$, then $\esc{M_A w_i, w_i}\esc{M_B w_i, w_i} = c_n^2$ for all $i = 1,\dots,n$, and Corollary \ref{cor:dir-lp} iv) implies that $A = B = B\bigl(z,\frac{1}{2}\bigr)$ up to sets of measure zero for some $z\in \R^n$.
\end{proof}

\begin{remark}\label{rem:directional-stronger}
To see that \eqref{eq:moi-main} does not follow from \eqref{eq:loewner-main}, first note that it reads $\Tr(X)\Tr(Y)  \leq n^2$ with $X = c_n^{-1}M_A$ and $Y = c_n^{-1}M_B$. Taking $ \varepsilon > 0$, $X = \operatorname{diag}(\varepsilon, \varepsilon^{-1})$ and $Y = X^{-1}$ in $\R^2$, we have that $X^{1/2} Y X^{1/2} = \Id$ and $\Tr(X)\Tr(Y) = (\varepsilon + \varepsilon^{-1})^2 > 4$ for $\varepsilon \neq 1$. 
\end{remark}

\textbf{AI-assisted tools.} After a first version of the manuscript was complete, the author used a large language model to assist in verifying the correctness of the proofs in Sections \ref{s:background}--\ref{s:inertia}. In this process, the model found a gap in the characterization of the equality case of inequality \eqref{eq:dir-lp} in Theorem \ref{thm:dir-lp} and proposed a fix, which was subsequently checked and simplified by the author. The model was also used for proofreading, which resulted in several linguistic corrections, and to prepare some BibTeX entries for the bibliography. The author takes full responsibility for the content of this paper. 

\bibliographystyle{acm}
\bibliography{intertial_Santalo}

\end{document}